\documentclass[11pt]{article}
\usepackage{amsmath,amssymb,amsthm}
\usepackage[margin=1.1in]{geometry}
\usepackage[colorlinks=true,urlcolor=blue]{hyperref}
\usepackage{booktabs,xcolor,listings}
\newtheorem{theorem}{Theorem}[section]
\newtheorem{proposition}[theorem]{Proposition}
\newtheorem{lemma}[theorem]{Lemma}
\newtheorem{corollary}[theorem]{Corollary}
\newtheorem{conjecture}[theorem]{Conjecture}
\theoremstyle{definition}
\newtheorem{remark}[theorem]{Remark}

\newcommand{\R}{\mathbb{R}}
\newcommand{\dd}{\,\mathrm{d}}
\newcommand{\Prob}{\mathcal{P}}
\newcommand{\Sgn}{\mathcal{M}_1}
\newcommand{\Mp}{M^{+}}
\newcommand{\Rc}{\mathcal{R}}
\newcommand{\Kc}{\mathcal{K}}

\DeclareMathOperator{\supp}{supp}
\DeclareMathOperator{\conv}{conv}
\DeclareMathOperator{\dist}{dist}

\title{When Positivity Matters II:\\[2pt] Reuleaux Triangle\\[4pt]}
\author{Steven Finch\\
MIT Sloan School of Management}
\date{\today}

\begin{document}
\maketitle

\begin{abstract}
How far apart, on average, can two random points of a Reuleaux triangle be?
Let $\Rc$ be the boundary of the Reuleaux triangle of width $1$. We study the
two versions of this question from Part~I: the maximal energy $\Mp(\Rc)$ of
the distance kernel over probability measures, and its signed cousin $M(\Rc)$
over signed measures of total mass one. Numerically,
$\Mp(\Rc)=0.667527736432367$, with an estimated error of at most
$2\times10^{-15}$. The optimal probability measure $\mu_0$ puts an atom of mass
$0.29938106$ at each of the three corners and spreads the rest thinly along
the arcs. It leaves six tiny gaps empty, each about $4\times10^{-4}$ long, one
on each side of each corner. Inside these gaps the potential of $\mu_0$ dips 
below $\Mp(\Rc)$ by about $1.2\times10^{-11}$. Hence, numerically, 
$\supp\mu_0\ne\Rc$ and $\Mp(\Rc)<M(\Rc)$, even though $\Rc$ contains no three 
collinear points. The difference is astonishingly small: numerically,
$M-\Mp\approx6.1\times10^{-18}$. This contradicts,
numerically, the full-support conjecture of Larcher, Schmid and Wolf. Along 
the way we show that $M(X)\le\pi D/4$ for every compact planar set of
diameter $D$, with equality for the solid disk, and that the corresponding
problem for $\Mp$ reduces to curves of constant width.
\end{abstract}

\tableofcontents

%======================================================================
\section{Introduction}
%======================================================================

Suppose you may scatter one unit of sand on a curve, and you want two grains,
picked independently at random, to be as far apart as possible on average.
Where should the sand go? Part~I~\cite{FinchI} took up this question for
polygons, circles, ellipses and an ellipsoid. It kept meeting the same
theme: sometimes the best distribution needs \emph{negative} sand, and then
positivity matters. On an elongated ellipse, for instance, the optimal
nonnegative distribution abandons the middle of the long, nearly flat
sides altogether.

The Reuleaux triangle has no flat sides at all. It is strictly convex, and
every one of its boundary points sits on a circular arc of radius $1$. One
might therefore expect the sand to cover the whole curve. It almost does. It
misses six gaps, each about $4\times10^{-4}$ long. Measured as an energy, the
price of positivity is about $6\times10^{-18}$. This paper is the story of
those gaps: how we found them, why they are there, and why an earlier
computation could not see them.

\subsection{Recap of Part I}
For compact $A\subset\R^d$ and finite signed Borel measures $\sigma$, let
\[
I(\sigma)=\iint|x-y|\dd\sigma(x)\dd\sigma(y),\qquad
U_\sigma(x)=\int|x-y|\dd\sigma(y).
\]
If $\mu$ is a probability measure and $X,Y$ are independent with law $\mu$,
then $I(\mu)=\mathbb{E}|X-Y|$. The \emph{potential} $U_\mu(x)$ is the average
distance from the fixed point $x$ to a random point with law $\mu$. Write
\[
\Mp(A)=\max_{\mu\in\Prob(A)}I(\mu),\qquad M(A)=\sup_{\nu\in\Sgn(A)}I(\nu)
\]
following Hinrichs, Nickolas and Wolf~\cite{HNW11}. Here $\Prob(A)$ is the
set of Borel probability measures on $A$, and $\Sgn(A)$ is the set of finite
signed Borel measures on $A$ of total mass $1$. Clearly $\Mp(A)\le M(A)$. We
use the following facts from Part~I~\cite{FinchI}:
\begin{itemize}
\item \emph{(Björck~\cite{Bjo56}.)} The maximizer $\mu_0$ of $\Mp$ is
  unique, and $U_{\mu_0}\le\Mp$ on $A$, with equality on $\supp\mu_0$. In
  words: no point of $A$ is farther, on average, from the optimal sand than
  the sand is from itself, and points that carry sand are exactly that far.
\item \emph{(Criterion.)} $\Mp(A)=M(A)$ if and only if $U_{\mu_0}$ is
  constant on $A$.
\item \emph{(Bracketing.)} Every signed mass-one $\nu$ gives
  $\Mp(A)\le2\max_AU_\nu-I(\nu)$. So any trial measure gives an upper bound,
  and the bound is good when the trial potential is nearly flat.
\item \emph{(Negative definiteness.)} The kernel is strictly conditionally
  negative definite: $I(\sigma)<0$ whenever $\sigma(A)=0$ and $\sigma\neq0$.
\item \emph{(Width bound.)} For planar $X$,
  $M(X)\le\frac18\int_0^{2\pi}w(\theta)\dd\theta$, where $w(\theta)$ is the
  width of $\conv X$ in direction $\theta$ and $\conv X$ denotes the convex
  hull of $X$.
\item \emph{(Curvature lemma.)} Along a $C^2$ path with $|x''|\le\kappa$, the
  potential $g$ of a probability measure satisfies $g''\ge-\kappa$. Potentials
  cannot bend downward faster than the path itself bends.
\end{itemize}

\subsection{The Reuleaux triangle}
Let $V_1,V_2,V_3$ be the vertices of an equilateral triangle with unit
sides. The boundary $\Rc$ consists of three circular arcs of radius $1$. Arc
$k$ is centered at $V_k$ and joins the other two vertices. The curve is named
after Franz Reuleaux, who used it in his study of
mechanisms~\cite{Reu1876}. It is a curve of \emph{constant width}~$1$: squeezed
between two parallel lines at distance $1$, it can be turned freely and always
touches both, just as a disk of diameter $1$ would. By Barbier's
theorem~\cite{Bar1860}, every curve of constant width $1$ has perimeter $\pi$.
$\Rc$ has three corners, each with interior angle $120^\circ$. It is
\emph{strictly convex}, so it contains no three collinear points, and
Wilson's theorem (Part~I) says nothing about it. Its symmetry group is the
dihedral group of order $6$.

\subsection{Main findings}
\begin{itemize}
\item $\Mp(\Rc)=0.667527736432367$, with estimated error at most
$2\times10^{-15}$ (Richardson extrapolation, Section~\ref{sec:Mp}). This
lies inside the bracket
$0.6675277364323242\le\Mp(\Rc)\le0.6675277364336427$ of
Proposition~\ref{prop:cert}, which is rigorous apart from floating-point
roundoff (it is not computed in interval arithmetic).
\item The extremal measure carries an atom of mass $0.29938106$ at each
  corner (total $0.89814319$). Only about $0.1019$ of the mass is spread along
  the arcs. Its density peaks at $0.037$ per unit length, at the arc
  midpoints.
\item On each side of each corner there is a gap of length about
  $4\times10^{-4}$ that carries no mass. Inside the gaps the potential dips
  below $\Mp$ by $1.23\times10^{-11}$, and the dip does not change as the mesh
  is refined (Section~\ref{sec:gaps}). This indicates that $U_{\mu_0}$ is not
  constant, and hence, numerically, $\Mp(\Rc)<M(\Rc)$.
\item The difference $M-\Mp$ is extraordinarily small. It equals the limit of
  the discrete differences $M_n-\Mp_n$ (Lemma~\ref{lem:discrete}). We compute
  these without cancellation, using the identity of
  Section~\ref{sec:gapsize}, and check them in high precision. Numerically,
  $M-\Mp\approx6.1\times10^{-18}$.
\item Larcher, Schmid and Wolf~\cite{LSW00} conjectured full support. Their
  node spacing ($7.7\times10^{-4}$) is about twice the gap length, so their
  computation could not have detected the gaps.
\end{itemize}

\subsection{Why the Reuleaux triangle? Sets of given diameter}
Distances grow with size, so a fair contest compares sets of the same
diameter $D$. Both energies scale linearly: $M(tX)=t\,M(X)$ and
$\Mp(tX)=t\,\Mp(X)$ for $t>0$. So we may compare $M(X)/D(X)$ and
$\Mp(X)/D(X)$. For $M$ the contest is settled.

\begin{theorem}\label{thm:diam}
	Every compact $X\subset\R^2$ of diameter $D$ satisfies
	$\Mp(X)\le M(X)\le\pi D/4$. The constant $\pi/4$ is sharp: the solid disk
	of diameter $D$ has $M=\pi D/4$. For this solid disk, however, the supremum
	defining $M$ is not attained: no signed measure $\nu\in\Sgn$ of total mass
	one on the disk has $I(\nu)=\pi D/4$.
\end{theorem}

\begin{proof}
The first inequality holds because $\Prob(X)\subset\Sgn(X)$. For the second,
let $u$ be a unit vector. The width of $\conv X$ in direction $u$ is
$\max_{x\in X}\langle x,u\rangle-\min_{y\in X}\langle y,u\rangle$, because a
linear function attains its maximum over $\conv X$ at a point of $X$. If the
maximum and minimum are attained at $x$ and $y$, the width equals
$\langle x-y,u\rangle\le|x-y|\le D$. So every width of $\conv X$ is at most
$D$, and the width bound of Part~I gives $M(X)\le\frac18\cdot2\pi D=\pi D/4$. 
Hinrichs, Nickolas and Wolf~\cite{HNW11} showed that the closed unit disk
$B^2$ (radius $1$, diameter $2$) has $M(B^2)=\pi/2$, and that no signed
mass-one measure on $B^2$ attains this value. Scaling by $D/2$ (which
multiplies every energy by $D/2$ and maps signed mass-one measures to signed
mass-one measures) gives $M=\pi D/4$ for the closed disk of diameter $D$,
again not attained by any measure.
\end{proof}

\noindent Thus the shape problem for $M$ has a winner, the disk, even though
on the disk itself the best mass distribution exists only as a limit.
For $\Mp$ the picture is different. The disk of diameter $1$ has only
$\Mp=2/\pi\approx0.6366$ (the uniform measure on its boundary circle; see
Lemma~\ref{lem:bjorck} and Part~I). The equilateral triangle, or just its
vertex set, has $2/3$, and $\Rc$ has $0.6675$.

\begin{proposition}\label{prop:cw}
Let $\Gamma^+=\sup\{\Mp(X)/D(X)\}$ over compact planar $X$ with $D(X)>0$.
Then $\Gamma^+$ equals the maximum of $\Mp(\partial K)$ over planar convex
bodies $K$ of constant width $1$, and this maximum is attained.
\end{proposition}
\noindent The proof is in Appendix~\ref{app:cw}. In outline: every planar set
of diameter $1$ fits inside a body of constant width $1$; enlarging a set
cannot decrease $\Mp$; the optimal mass of a convex body may be moved to its
boundary; and the bodies of constant width $1$ form a compact family on which
$\Mp$ is continuous.

\begin{conjecture}\label{conj:reuleaux}
$\Gamma^+=\Mp(\Rc)=0.6675277364\ldots$, attained only by the Reuleaux
triangle.
\end{conjecture}

\noindent Among planar bodies of constant width, the Reuleaux triangle is
already famous for winning a classical contest. By the Blaschke--Lebesgue
theorem it has the least area~\cite{Bla15}; see Eggleston's short
proof~\cite{Egg52} and the references there. So the disk is extremal for $M$
(Theorem~\ref{thm:diam}), while, conjecturally, the Reuleaux triangle is
extremal for $\Mp$: positivity decides which shape wins. A closely related
conjecture, that the Reuleaux triangle maximizes the ``magic number''
$r(X)/D(X)$, goes back to Cleary--Morris--Yost~\cite{CMY86} and
Nickolas--Yost~\cite{NY88}; see Appendix~\ref{app:rv}.

\begin{remark}
For a body of constant width $1$ we have $w\equiv1$, so the width bound gives
the same ceiling, $\pi/4\approx0.7854$, for every such body. The solid disk
reaches it. The Reuleaux triangle does not come close: by
Section~\ref{sec:gapsize}, $M(\Rc)$ exceeds $\Mp(\Rc)\approx0.6675$ by only
about $6\times10^{-18}$. Note also that $M$, unlike $\Mp$, can tell a convex
body from its boundary. The circle of diameter $1$ has
$M=\Mp=2/\pi$ (Part~I), while the solid disk has $M=\pi/4$. By contrast,
$\Mp(K)=\Mp(\partial K)$ for every convex $K$ (Lemma~\ref{lem:bjorck}). This
is why Proposition~\ref{prop:cw} is stated for $\Mp$ only.
\end{remark}

%======================================================================
\section{Elementary bounds}\label{sec:elem}
%======================================================================

The simplest guess is to put all the sand on the corners. The vertex measure
$\nu_3=\frac13(\delta_{V_1}+\delta_{V_2}+\delta_{V_3})$ has energy $2/3$. Is it
optimal? Look at its potential on arc~$1$. If $\alpha\in[0,\pi/3]$ is the
angle at $V_1$ measured from $V_2$, the distances to $V_1,V_2,V_3$ are $1$,
$2\sin\frac\alpha2$ and $2\sin\frac{\pi/3-\alpha}2$. The sum of the two sines
is concave and symmetric about $\alpha=\pi/6$, so the potential is largest at
the arc midpoint. That point is at distance $1$ from the center of its arc
and at distance $2\sin\frac\pi{12}$ from the arc's two endpoints, so the
potential there is
$\frac13\big(1+4\sin\frac\pi{12}\big)=0.678425>\frac23$. The midpoints are
farther, on average, from the sand than the sand is from itself. By first
variation (Part~I), moving a little sand there helps, so $\nu_3$ is not
optimal. Bracketing gives
\[
\tfrac23<\Mp(\Rc)\le2(0.678425)-\tfrac23=0.690184 .
\]
The width bound gives $M(\Rc)\le\pi/4\approx0.7854$.

%======================================================================
\section{Computing $\Mp(\Rc)$}\label{sec:Mp}
%======================================================================

\paragraph{Method (Appendix~\ref{app:num}).} By symmetry it is enough to
work on one sixth of the curve: the half-arc from an arc midpoint
($\varphi=0$) to a corner ($\varphi=\pi/6$). We place $m$ equal steps in arc
length on it and copy the nodes by the six symmetries. This gives $n=6m$
points, including the corners. The optimal nonnegative weights come from a
symmetry-reduced \emph{active-set} solve. First solve for weights that make
the potential constant at all nodes. Then switch off the nodes where the
weight comes out negative, solve again, and repeat until the weights are
nonnegative and no switched-off node wants to come back. Bracketing then gives
the upper bound (Proposition~\ref{prop:cert}). As a check, the reduced and
unreduced solves agree to $1.1\times10^{-16}$ at $m=40$.

\begin{center}\small
\begin{tabular}{@{}rlllll@{}}
\toprule
$n$ & lower & upper & width & corner mass & support\\
\midrule
1500 & 0.667527733926 & 0.667527815344 & $8.14\times10^{-8}$ & 0.89815017 & 1500\\
3000 & 0.667527735806 & 0.66752775616 & $2.04\times10^{-8}$ & 0.89814424 & 3000\\
6000 & 0.667527736276 & 0.667527741364 & $5.09\times10^{-9}$ & 0.89814319 & 6000\\
12000 & 0.667527736393 & 0.667527737665 & $1.27\times10^{-9}$ & 0.89814322 & 11994\\
24000 & 0.667527736423 & 0.667527736741 & $3.18\times10^{-10}$ & 0.89814319 & 23988\\
48000 & 0.66752773643 & 0.667527736509 & $7.95\times10^{-11}$ & 0.89814319 & 47970\\
96000 & 0.667527736432 & 0.667527736452 & $1.99\times10^{-11}$ & 0.89814319 & 95928\\
192000 & 0.667527736432 & 0.667527736437 & $4.97\times10^{-12}$ & 0.89814319 & 191856\\
384000 & 0.667527736432 & 0.667527736434 & $1.25\times10^{-12}$ & 0.89814319 & 383706\\
\bottomrule
\end{tabular}
\end{center}

\noindent The ``upper'' column is $2\max_{\rm grid}U-\text{lower}$, without
the curvature correction of Proposition~\ref{prop:cert} below. Notice the
last column: from $n=12000$ on, a few nodes are left without mass. These are
the first signs of the gaps of Section~\ref{sec:gaps}.

\paragraph{Convergence.} If the error behaves like $C/n^2$, then doubling $n$
divides it by $4$. The combination $\frac13(4X(2n)-X(n))$ cancels the
$C/n^2$ term, leaving a much smaller remainder. This is Richardson's
``deferred approach to the limit''~\cite{RG27}. The observed orders of the
lower bounds are $1.99999$, $1.99999$, $2.00003$, $1.99992$, $2.00046$,
$1.99887$, $2.0006$; the last is affected by roundoff. One Richardson step
gives $0.667527736432363$, and then $0.667527736432366$ or $0.667527736432367$
for every later pair of lower bounds. The upper bounds give
$0.667527736432366$ or $0.667527736432367$ from $n=3000$ on. Hence
\[
\Mp(\Rc)=0.667527736432367\ (\pm2\times10^{-15}),\ \
0.6675277364323242\le\Mp(\Rc)\le0.6675277364336427;
\]
the second being the bracket of Proposition~\ref{prop:cert} at $n=384000$,
rigorous apart from floating-point roundoff. (Richardson applied to the 
curvature-corrected upper bounds gives $\ldots366$ to $\ldots368$ in 
the last digits.)

The bracket below is rigorous apart from floating-point roundoff. It uses
only quantities that can be checked directly from the computed weights, so
it does not matter how accurately the linear systems were solved.

\begin{proposition}[A posteriori bracket]\label{prop:cert}
Let $w_i\ge0$ be weights on node orbits with $\sum_i{\rm mult}_iw_i=1$,
and let $\mu_w\in\Prob(\Rc)$ put mass $w_i$ at each point of orbit~$i$. Let
$\lambda\in\R$, $U=U_{\mu_w}$, and
$\delta=\max_{i\in S}|U(x_i)-\lambda|$ for some set $S$ of nodes containing
every $i$ with $w_i>0$. Let $\bar U$ be the maximum of $U$ on a grid of
spacing $h_g$ on the half-arc $0\le\varphi\le\pi/6$, including both
endpoints. Then
\[
\lambda-\delta\ \le\ I(\mu_w)\ \le\ \Mp(\Rc)\ \le\
2\big(\bar U+\tfrac18h_g^2\big)-\lambda+\delta .
\]
\end{proposition}
\begin{proof}
The weights are invariant under the symmetry group, so $U$ is constant on
each orbit. Hence
$I(\mu_w)=\int U\dd\mu_w=\sum_i{\rm mult}_iw_iU(x_i)$. The coefficients
${\rm mult}_iw_i$ are nonnegative, sum to $1$ and vanish off $S$, so
$|I(\mu_w)-\lambda|\le\sum_i{\rm mult}_iw_i|U(x_i)-\lambda|\le\delta$.
Since $\mu_w$ is a probability measure, $I(\mu_w)\le\Mp(\Rc)$.

For the upper bound, Bracketing with $\nu=\mu_w$ gives
$\Mp(\Rc)\le2\max_\Rc U-I(\mu_w)\le2\max_\Rc U-\lambda+\delta$. The half-arc
is a fundamental domain of the symmetry group, so $\max_\Rc U$ is attained
on it. It remains to bound $U$ between grid points. Let
$g(\varphi)=U(x(\varphi))$ on a grid cell $[a,b]$, $b-a=h_g$. The arc has
curvature~$1$, so the curvature lemma gives $g''\ge-1$ (in the distributional
sense). Let $\ell$ be the linear interpolant of $g$ at $a$ and $b$, and let
$q(\varphi)=\frac12(\varphi-a)(b-\varphi)$, so that $q''=-1$. Then
$g-\ell-q$ is convex and vanishes at $a$ and $b$, hence is $\le0$ on
$[a,b]$. Since $q\le h_g^2/8$, we get
$g\le\ell+q\le\max(g(a),g(b))+h_g^2/8$, and so
$\max_\Rc U\le\bar U+h_g^2/8$.
\end{proof}

\begin{remark}
In the code (Appendix~\ref{app:code}), $\lambda$ is \texttt{"M+ lower"},
$\delta$ is \texttt{"nodeCheck"} (with $S$ the active set), and $\bar U$ is
the maximum over a grid $16\times$ finer than the nodes. $U$ is evaluated
directly from distances, not through the linear solves. So the bracket holds
however badly conditioned those solves are, up to roundoff in evaluating $U$
and $\sum{\rm mult}_iw_i$. It is not interval arithmetic. 
For scale: $\delta$, which measures roundoff and solver error together at
the active nodes, is at most $4.0\times10^{-15}$, three orders of magnitude
below the bracket width $1.3\times10^{-12}$; but this is an observation, not
a bound.
$\delta$ grows only
from $5.6\times10^{-16}$ ($m=1000$) to $4.0\times10^{-15}$ ($m=64000$). The
run at $m=32000$ raised \texttt{LinearSolve::luc} warnings, which therefore
do not affect it.
\end{remark}

\noindent The errors are approximately
$\Mp-\text{lower}\approx5.64\times10^{-3}/n^2$ and
$\text{upper}-\Mp\approx0.178/n^2$.

\paragraph{A lesson.} It is tempting to crowd the nodes toward the corners,
where the action is. This made things worse. At $m=2000$ the bracket width
was $5.1\times10^{-9}$ with graded nodes, against $1.27\times10^{-9}$ with
uniform ones, and \texttt{LinearSolve} warned of bad conditioning. The
crowded nodes sit too close to the heavy corner atoms.

%======================================================================
\section{The extremal measure: atoms, density and gaps}\label{sec:gaps}
%======================================================================

\subsection{Corner atoms and the density}
The corner mass is stable at $0.89814319$ from $n=6000$ on, that is,
$0.29938106$ per corner. LSW's sample counts give $0.2993809$. So almost
$90\%$ of the sand sits on the corners, which is natural, since the corners
are the points that are farthest apart. The remaining mass $0.10185681$,
about $0.0340$ per arc, has a density (per unit arc length) that peaks at
about $0.037$ at the arc midpoint. This matches the peak of LSW's Fig.~1,
about $1420$ counts per node, which corresponds to
$1420/(5\times10^7\cdot\pi/4095)\approx0.037$. Toward each corner the density
falls steeply, to a few times $10^{-3}$ near $\varphi\approx0.521$.

\subsection{The gaps}
Let $h=(\pi/6)/m$. The nodes that receive zero weight are always contiguous
and adjacent to the corner:
\begin{center}\small
\begin{tabular}{@{}rrcll@{}}
\toprule
$m$ & dropped & gap length bracket & $\min(U-\lambda)$ in gap & $\max(U-\lambda)$ at dropped nodes\\
\midrule
2000 & 1 & $[2.62,\,5.24]\times10^{-4}$ & $-1.06\times10^{-11}$ & $-3.5\times10^{-12}$\\
4000 & 2 & $[2.62,\,3.93]\times10^{-4}$ & $-1.23\times10^{-11}$ & $-6.8\times10^{-12}$\\
8000 & 5 & $[3.27,\,3.93]\times10^{-4}$ & $-1.22\times10^{-11}$ & $-2.6\times10^{-12}$\\
16000 & 12 & $[3.93,\,4.25]\times10^{-4}$ & $-1.23\times10^{-11}$ & $-1.2\times10^{-13}$\\
32000 & 24 & $[3.93,\,4.09]\times10^{-4}$ & $-1.23\times10^{-11}$ & $-1.8\times10^{-13}$\\
64000 & 49 & $[4.01,\,4.09]\times10^{-4}$ & $-1.23\times10^{-11}$ & $-6.1\times10^{-14}$\\
\bottomrule
\end{tabular}
\end{center}
Here $\lambda$ is the discrete optimum and $U$ its potential. If $k$ nodes
are dropped, the gap ends between the $k$th and $(k+1)$st nodes, hence the
bracket $[kh,(k+1)h]$. Three observations:
\begin{itemize}
\item The number of dropped nodes grows in proportion to $m$, as it must for
  a gap of fixed length. The gap length is
  $\ell\approx(4.01\text{--}4.09)\times10^{-4}$, on each side of each corner:
  six gaps, each about $0.04\%$ of an arc.
\item The dip stays at $-1.23\times10^{-11}$ from $m=4000$ to $64000$.
  Over the same range the discretization error (half the bracket width)
  falls like $h^2$ by a factor of $256$, to $6.6\times10^{-13}$. This
  strongly suggests that the dip persists in the continuum, rather than
  being an artifact of the grid.
\item The potential is below $\lambda$ at every dropped node, as the
  Karush--Kuhn--Tucker (KKT) conditions require. These are the discrete form
  of Björck's facts: potential equal to $\lambda$ where there is mass, and at
  most $\lambda$ where there is none.
\end{itemize}

\begin{corollary}[numerical]
	The dip shows, numerically, that $U_{\mu_0}$ is not constant on $\Rc$. Hence,
	by the Criterion, $\Mp(\Rc)<M(\Rc)$, numerically. Separately, the dropped
	nodes show, numerically, that $\supp\mu_0\ne\Rc$.
\end{corollary}

\begin{remark}
	A gap in the support is not enough by itself to give $\Mp<M$. On the segment
	$[0,1]$, the measure $\frac12(\delta_0+\delta_1)$ has potential
	$\frac12\big(x+(1-x)\big)=\frac12$ everywhere, so $\Mp=M$ even though the
	support is only $\{0,1\}$. The implications run the other way:
	$\Mp<M$ means $U_{\mu_0}$ is not constant (the Criterion), and since
	$U_{\mu_0}=\Mp$ on $\supp\mu_0$, a nonconstant potential forces
	$\supp\mu_0\ne\Rc$. So the evidence for $\Mp<M$ is the dip, not the gaps
	themselves. The gaps alone do suffice to contradict the full-support
	conjecture of Larcher, Schmid and Wolf.
\end{remark}

\noindent\emph{Status.} This is strong numerical evidence, not a proof. The
bracket controls $\mu_0$ in the energy norm, and a bracket of width
$5\times10^{-12}$ controls potentials only to about
$\sqrt{5\times10^{-12}}\approx2\times10^{-6}$, far more than the dip. A proof
would need a different method, such as a free-boundary solver with
interval bounds.

\subsection{Why gaps appear beside the corners}
Here is a heuristic explanation. On arc~$1$, with arc length $\varphi$, the
kernel restricted to the arc is $f(\varphi-\psi)$ with $f(x)=2|\sin\frac x2|$, 
the chord length. A short computation (Appendix~\ref{app:local}) gives 
$(\partial_\varphi^2+\frac14)f=2\delta$ on $|x|<2\pi$, which contains 
every difference $\varphi-\psi$ of two points on one arc. So
the operator $\partial^2+\frac14$ turns the potential of mass \emph{on} the
arc back into its density. Applying it to $U_{\mu_0}=\Mp$ on the interior of
the support gives a local second-kind equation:
\[
\rho(\varphi)=\frac{\Mp}{8}-\frac12\Big(\partial_\varphi^2+\tfrac14\Big)V_{\rm other}(\varphi)
\]
where $V_{\rm other}$ is the potential of the mass not on arc~$1$. Atoms at
arc~$1$'s own endpoints drop out. Near a corner, let $s$ and $t$ be the arc
lengths from the corner along arcs $1$ and $2$. The two arcs meet at
$120^\circ$, so the law of cosines gives
$|x(s)-y(t)|\approx\sqrt{s^2+st+t^2}$, whose second $s$-derivative is
$k(s,t)=\frac34t^2(s^2+st+t^2)^{-3/2}\ge0$. Thus
\[
\rho_1(s)=g(s)-\tfrac12\int_0^\delta k(s,t)\,\rho_2(t)\dd t
\]
with $g$ bounded. Since $\int_0^\delta k(s,t)\dd t\sim\frac34\log(1/s)$,
mass near the corner on the adjacent arc pushes the required density
\emph{down}, by an amount that grows logarithmically as $s\to0$. A positive
density cannot satisfy this all the way to the corner. The extremal measure
therefore gathers an atom at the corner and clears out a small neighborhood
beside it. In plain words, sand just beside a corner is too close to the sand
just around the corner.

A heuristic for the signed equilibrium (if it exists): with $\rho_1=\rho_2$
slowly varying, $\rho\,\big(1+\frac38\log\frac1s\big)\approx g(0)$, so
$\rho(s)\approx\frac{8g(0)}{3\log(1/s)}\to0$ at the corners, with the sign
of $g(0)$.

The signed discrete weights do not bear this out. For $2000\le m\le64000$
the signed weights are negative exactly at the $1$, $2$, $4$, $8$, $16$,
$33$ nodes nearest each corner (the corner atom itself is positive). The
last negative node is at distance $d=2.62\times10^{-4}$ from the corner for
$m\le32000$, and at $d=2.70\times10^{-4}$ for $m=64000$. The next node is
positive, at $d=5.24$, $3.93$, $3.27$, $2.95$, $2.78$, $2.78\times10^{-4}$
respectively. Because the node sets are nested, these brackets are nested
too, and together they say that the signed density changes sign at a fixed
distance $d_0\in[2.70,\,2.78]\times10^{-4}$ from each corner, instead of
tending to $0$ at the corner. In $10^{-3}\le d\le10^{-2}$ the plot of
$1/\rho$ against $\log d$ is clearly convex rather than linear. The signed 
corner atoms ($0.8981436657$ in total at $m=32000$ and $0.8981436775$ 
at $m=64000$, still increasing by amounts roughly halving with $m$) exceed 
the positive ones ($0.8981431912$). Note that $d_0$ is smaller than the gap length
$\ell\approx4\times10^{-4}$: at $m=64000$, for instance, the $33$ negative
nodes lie inside the $49$ dropped ones. So the negative part of the signed
weights lies inside the gaps of $\supp\mu_0$, as
Proposition~\ref{prop:ident} requires. A Mellin analysis of $k$ remains
the rigorous route.

\subsection{The density at the edge of a gap}
What does the density look like just as it runs out of room? Only two
behaviors are possible.

\begin{lemma}\label{lem:jump}
Suppose the edge $e$ of a gap carries no atom and the data near $e$ are
smooth. Then either the density of $\mu_0$ jumps at $e$, from a positive
value to $0$, or it vanishes there at least quadratically. In particular it
cannot vanish linearly.
\end{lemma}
\noindent The proof is in Appendix~\ref{app:local}. The last positive
densities at $m=8000,16000,32000$ are $9.6\times10^{-5}$, $4.5\times10^{-4}$
and $1.2\times10^{-4}$, with no trend. This is consistent with a small jump,
but one node cannot measure it. Fitting linear or square-root vanishing gave
estimates that drifted in opposite directions, as Lemma~\ref{lem:jump}
predicts. In Part~I the ellipses $E_{3,1}$ and $E_{5,1}$ showed such jumps
clearly.

%======================================================================
\section{How large is $M-\Mp$?}\label{sec:gapsize}
%======================================================================

The gaps tell us that $M-\Mp$ is positive. How positive? The next identity
says: about the depth of the dip times the negative mass the signed measure
puts in the gaps.

\begin{proposition}\label{prop:ident}
If a signed equilibrium $\nu$ exists on $A$ ($U_\nu\equiv M$), then
\[
M-\Mp=\int\big(U_{\mu_0}-\Mp\big)\dd\nu
=\int_{A\setminus\supp\mu_0}\big(\Mp-U_{\mu_0}\big)\dd(-\nu).
\]
In particular, if $\Mp<M$, then $\nu$ has negative mass in the gaps of
$\supp\mu_0$.
\end{proposition}
\begin{proof}
By Fubini, $\int U_{\mu_0}\dd\nu=\int U_\nu\dd\mu_0=M$, and
$\int\Mp\dd\nu=\Mp$ since $\nu$ has mass $1$. The integrand vanishes on
$\supp\mu_0$ by Björck's facts.
\end{proof}

A cruder bound needs no signed equilibrium at all.

\begin{lemma}\label{lem:lower}
For every $x\in A$, with $d=\Mp-U_{\mu_0}(x)\ge0$,
\[
M-\Mp\ \ge\ \frac{d^2}{2U_{\mu_0}(x)-\Mp}.
\]
\end{lemma}
\begin{proof}
For $\eta>0$ let $\nu_\eta=\mu_0+\eta(\mu_0-\delta_x)\in\Sgn(A)$. Expanding
the quadratic form,
\[
I(\nu_\eta)=\Mp+2\eta d+\eta^2I(\delta_x-\mu_0),\qquad
I(\delta_x-\mu_0)=\Mp-2U_{\mu_0}(x)<0 ;
\]
the last by negative definiteness. The maximum over $\eta$ is at
$\eta=d/(2U_{\mu_0}(x)-\Mp)$, where $I(\nu_\eta)-\Mp$ equals the stated bound.
\end{proof}

\noindent For $\Rc$, with $d=1.23\times10^{-11}$, this gives only
$M-\Mp\gtrsim2\times10^{-22}$. Proposition~\ref{prop:ident} suggests a much
larger but still tiny value: the dip ($\lesssim10^{-11}$) times the negative
mass of $\nu$ in the six gaps, which is probably at most about $10^{-6}$.

To compute $M-\Mp$ we pass to finite node sets. The next lemma says this
loses nothing in the limit.

\begin{lemma}[Discrete approximation]\label{lem:discrete}
Let $A$ be compact with $M(A)<\infty$, and let $X_1\subset X_2\subset\cdots$
be finite subsets of $A$ with $\bigcup_nX_n$ dense in $A$. Let
$M_n=\sup_{\Sgn(X_n)}I$ and $\Mp_n=\max_{\Prob(X_n)}I$. Then
$M_n\uparrow M(A)$ and $\Mp_n\uparrow\Mp(A)$. Hence
\[
M(A)-\Mp(A)=\lim_{n\to\infty}\big(M_n-\Mp_n\big).
\]
\end{lemma}
\begin{proof}
\emph{(i) Monotonicity.} A measure on $X_n$ is also a measure on $X_{n+1}$
and on $A$, with the same mass, sign and energy. Hence $(M_n)$ and $(\Mp_n)$
are nondecreasing, with $M_n\le M(A)<\infty$ and $\Mp_n\le\Mp(A)$. So both
limits exist, and $\lim M_n\le M(A)$, $\lim\Mp_n\le\Mp(A)$.

\emph{(ii) The grids fill $A$.} Let
$\eta_n=\max_{x\in A}\dist(x,X_n)$, which is nonincreasing.
Suppose $\eta_n\ge\varepsilon>0$ for all $n$, and choose $x_n\in A$ with
$\dist(x_n,X_n)\ge\varepsilon$. By compactness some subsequence $x_{n_j}$
converges to some $x^*\in A$. By density there is $p\in X_N$, for some $N$,
with $|p-x^*|<\varepsilon/2$, and by nestedness $p\in X_n$ for all $n\ge N$.
For $j$ large, $n_j\ge N$ and $|x_{n_j}-x^*|<\varepsilon/2$, so
$\dist(x_{n_j},X_{n_j})\le|x_{n_j}-p|<\varepsilon$, a contradiction. Hence
$\eta_n\to0$.

\emph{(iii) Transport to the grid.} Enumerate $X_n=\{p_1,\dots,p_N\}$ and
let $\pi_n(x)=p_j$, where $j$ is the least index minimizing $|x-p_j|$. Then
$\pi_n^{-1}(p_j)=\{x\in A:|x-p_j|\le|x-p_k|\ \forall k,\ |x-p_j|<|x-p_k|\
\forall k<j\}$ is an intersection of relatively closed and relatively open
sets, so $\pi_n$ is Borel, and $|\pi_nx-x|\le\eta_n$. For a finite signed
Borel measure $\nu$ on $A$ put $\nu_n=(\pi_n)_\#\nu$. Then
$\nu_n(X_n)=\nu(A)$, $|\nu_n|\le(\pi_n)_\#|\nu|$ gives
$\|\nu_n\|\le\|\nu\|$, and $\nu_n\ge0$ if $\nu\ge0$. By change of
variables, $I(\nu_n)=\iint|\pi_nx-\pi_ny|\dd\nu(x)\dd\nu(y)$, and the
triangle inequality gives $\big||\pi_nx-\pi_ny|-|x-y|\big|\le2\eta_n$.
Therefore
\[
|I(\nu_n)-I(\nu)|\le\iint2\eta_n\dd|\nu|\dd|\nu|=2\eta_n\|\nu\|^2\to0 .
\]

\emph{(iv) Conclusion.} For $\nu\in\Sgn(A)$ we have $\nu_n\in\Sgn(X_n)$, so
$M_n\ge I(\nu_n)\to I(\nu)$ and $\lim M_n\ge I(\nu)$. Taking the supremum
over $\nu$ gives $\lim M_n\ge M(A)$, and with (i), $M_n\uparrow M(A)$. The
same argument with $\nu\in\Prob(A)$ gives $\Mp_n\uparrow\Mp(A)$.
Subtracting the two limits completes the proof.
\end{proof}

\noindent The node sets of Section~\ref{sec:Mp} are nested (doubling $m$
halves $h$), and their union is dense in $\Rc$, so Lemma~\ref{lem:discrete}
applies.

\paragraph{A computable discrete version.} On a node set, let $s$ be the
signed weights (mass one, constant potential $M_n$) and $w$ the optimal
nonnegative weights (value $\Mp_n$, potential $U^+$). The discrete form of
Proposition~\ref{prop:ident} is
\[
M_n-\Mp_n=\sum_{i\notin\supp w}s_i\,\big(U^+_i-\Mp_n\big).
\]
This is a short sum of products of small, accurately computed quantities.
It avoids subtracting two nearly equal numbers $M_n$ and $\Mp_n$, which is
hopeless in double precision when the difference is below $10^{-15}$.

\paragraph{Results.}
The direct differences $M_n-\Mp_n$ in double precision are at roundoff level
($|\cdot|\le9\times10^{-16}$) and carry no information. The identity gives
\begin{center}\small
	\begin{tabular}{@{}rcccccc@{}}
		\toprule
		$m$ & 2000 & 4000 & 8000 & 16000 & 32000 & 64000\\
		\midrule
		$M_n-\Mp_n$ ($10^{-18}$) & 0.264042 & 4.868096 & 5.790407 & 6.013402 & 6.071517 & 6.0856$^*$\\
		Richardson ($10^{-18}$) & & & 6.0978 & 6.0877 & 6.0909 & 6.0903$^*$\\
		\bottomrule
	\end{tabular}
\newline
{\footnotesize $^*$Double precision; all other entries are exact to the digits shown.}
\end{center}

For $m\le32000$ both discrete problems were recomputed in high-precision
arithmetic. For $m=2000$ and $4000$ this was done by direct $50$-digit
solves. For $m=4000,\dots,32000$ it was done by mixed-precision iterative
refinement~\cite{Hig02}: solve in double precision, compute the residual in
$30$--$40$ digits, correct, and repeat. The two methods agree at $m=4000$ to
$22$ digits. The refinement converged at every $m$, gaining $7$--$9$ digits
per step. This includes $m=32000$, where the machine-precision factorization
raised \texttt{LinearSolve::luc}. Positivity and the KKT conditions hold for
the double-precision active sets, and $I$ is strictly concave on mass-one
measures, so these are the exact discrete optima. For each $m$ the direct
difference, the identity, and the energy form $-I(\nu_n-\mu_n)$ agree to
$22$ digits.

The double-precision values differ from the exact ones by $+4\times10^{-23}$,
$+3\times10^{-22}$, $+9\times10^{-23}$, $-1.4\times10^{-22}$ and
$+3.3\times10^{-22}$ for $m=2000,\dots,32000$. These errors have either sign
and do not grow with $m$. They are consistent with roundoff of about
$10^{-15}$ in the computed dips $U^+_i-\Mp_n$, multiplied by the signed mass
on the dropped nodes. The entry at $m=64000$ should therefore be accurate to
about $4\times10^{-22}$. The value at $m=2000$, where only one node is
dropped, is preasymptotic. The later increments shrink by factors $4.14$,
$3.84$ and $4.12$, close to the factor $4$ expected for $O(h^2)$ errors.

By Lemma~\ref{lem:discrete}, $M(\Rc)-\Mp(\Rc)=\lim_n(M_n-\Mp_n)$ exactly.
Numerically,
\[
M(\Rc)-\Mp(\Rc)\approx(6.090\pm0.002)\times10^{-18}.
\]
The Richardson estimates oscillate with decreasing amplitude, probably
because the gap edge moves relative to the grid as $m$ doubles. The last two
differ by $6\times10^{-22}$. Every $M_n-\Mp_n$ with $m\ge2000$ is positive,
but a positive sequence can have limit $0$, so this does not prove $\Mp<M$.
It is the same phenomenon as the dip of Section~\ref{sec:gaps}, measured
another way.

Moreover, every term of the identity has $U^+_i-\Mp_n\le0$, and the dip is
at most $1.23\times10^{-11}$. So the negative signed mass in the six gaps is
at least $6.07\times10^{-18}/1.23\times10^{-11}\approx5\times10^{-7}$, in
line with the heuristic above. The computed value at $m=64000$ is
$6.82\times10^{-7}$, carried by the $33$ negative nodes in each gap.
Conversely, these nodes alone contribute at least $M_n-\Mp_n$ to the
identity, because the dropped nodes with positive signed weight contribute
negative terms. So the dip they see averages at least
$6.09\times10^{-18}/6.82\times10^{-7}\approx8.9\times10^{-12}$, about three
quarters of its greatest depth. This is as it should be: the potential
equals $\Mp$ at the corner atom and again at the gap edge, so the dip is
deepest in between.

%======================================================================
\section{Comparison with Larcher--Schmid--Wolf}\label{sec:lsw}
%======================================================================

Larcher, Schmid and Wolf~\cite[Example~1]{LSW00} were the first to look
closely at this problem, and their numbers hold up remarkably well. They use
$N=4095$ nodes ($1365$ equal steps per arc, $\varepsilon=\pi/8190$) and
$5\times10^7$ samples. They report $M_{n,\varepsilon}=0.66752773609890692$
and node potentials in $[0.66752772628114554, 0.66752774747878951]$, and 
bracket $0.66752773<\Mp<0.66805$.
\begin{itemize}
\item The exact optimum on their grid is $0.6675277360960524$. Our fit
  $\Mp-5.64\times10^{-3}/N^2$ predicts $0.6675277360960$, in agreement to
  $10^{-13}$. Their value is $2.85\times10^{-12}$ \emph{above} the grid
  optimum, which is impossible in exact arithmetic. So about 11 of their 18
  printed digits are reliable, which is still very good. All signed weights
  on their grid are positive (minimum $1.08\times10^{-6}$), so on that grid
  the signed and positive problems coincide. The three corner atoms are
  $0.299381$ each.
\item Their own data, through bracketing, give an upper end of about
  $0.6675277589$ (nodes only, so not rigorous). This is $2\times10^{-8}$
  above the lower end, much narrower than their stated bracket.
\item They conjectured $\supp\mu_0=\Rc$. The gaps found here contradict
  this, but their grid could not have revealed them: their node spacing
  $\pi/4095\approx7.7\times10^{-4}$ exceeds the gap length.
\end{itemize}

%======================================================================
\section{Questions and computations}\label{sec:q}
%======================================================================
Much remains open, and several of these questions seem within reach.
\begin{enumerate}
\item Compute $\lim(M_n-\Mp_n)=M(\Rc)-\Mp(\Rc)$ to more digits, with
  certified error bounds, and prove that it is positive.
\item Does a signed equilibrium exist on $\Rc$? If so, what does its density
  do at the corners: does it follow the $1/\log$ heuristic, and with what
  sign?
\item Determine the gap length $\ell$ and the edge jump to many digits with
  a free-boundary solver. Its unknowns are $\Mp$, the corner atom, the edge,
  and the density on the support.
\item Prove rigorously that $U_{\mu_0}$ is not constant on $\Rc$
  (equivalently, by the Criterion, that $\Mp<M$). This would imply
  $\supp\mu_0\ne\Rc$.
\item Conjecture~\ref{conj:reuleaux}: compute $\Mp$ for Reuleaux pentagons
  and other curves of constant width.
\end{enumerate}

\appendix

%======================================================================
\section{Proofs}\label{app:local}
%======================================================================

\subsection{Proof of Proposition~\ref{prop:cw}}\label{app:cw}

\paragraph{Definitions.} A \emph{convex body} is a compact convex set
$K\subset\R^2$ with nonempty interior. For a nonempty compact set $K$ and a
unit vector $u$, the \emph{support function} is
$h_K(u)=\max_{x\in K}\langle x,u\rangle$, and the \emph{width} in direction
$u$ is $w_K(u)=h_K(u)+h_K(-u)$, the distance between the two supporting
lines perpendicular to $u$. $K$ has \emph{constant width $1$} if
$w_K(u)=1$ for every $u$. The \emph{Hausdorff distance} between nonempty
compact sets is
\[
d_H(A,B)=\max\Big\{\max_{a\in A}\dist(a,B),\ \max_{b\in B}\dist(b,A)\Big\},
\]
the smallest $\eta$ such that each set lies within $\eta$ of the other. We
write $D(A)$ for the diameter.

\paragraph{Three elementary facts.} Let $A\subset B$ be compact.
\begin{itemize}
\item[(F1)] \emph{Monotonicity}: $\Mp(A)\le\Mp(B)$, since every probability
  measure on $A$ is one on $B$, with the same energy.
\item[(F2)] \emph{Similarity}: if $T(x)=tQx+b$ with $t>0$ and $Q$
  orthogonal, then $\Mp(T(A))=t\,\Mp(A)$. Indeed $\mu\mapsto T_\#\mu$ is a
  bijection $\Prob(A)\to\Prob(T(A))$, and
  $I(T_\#\mu)=\iint|Tx-Ty|\dd\mu\dd\mu=t\,I(\mu)$. Also $D(T(A))=t\,D(A)$.
\item[(F3)] $\Mp(A)$ is finite and attained, by Part~I.
\end{itemize}

\begin{lemma}[Finitely many atoms suffice]\label{lem:finite}
Let $A$ be compact, $\mu\in\Prob(A)$ and $\eta>0$. There is a finitely
supported $\mu_\eta\in\Prob(A)$ with $|I(\mu_\eta)-I(\mu)|\le2\eta$. Hence
$\Mp(A)$ is the supremum of $I$ over finitely supported probability measures
on $A$.
\end{lemma}
\begin{proof}
By compactness, $A$ is covered by finitely many open disks $B_1,\dots,B_N$
of radius $\eta$ with centers $c_1,\dots,c_N\in A$. Put
$E_k=(A\cap B_k)\setminus(B_1\cup\dots\cup B_{k-1})$. These are disjoint
Borel sets covering $A$. Define $\pi(x)=c_k$ for $x\in E_k$, so
$|\pi(x)-x|<\eta$, and let
$\mu_\eta=\pi_\#\mu=\sum_k\mu(E_k)\delta_{c_k}$. By the triangle inequality,
$\big||\pi x-\pi y|-|x-y|\big|\le|\pi x-x|+|\pi y-y|<2\eta$. Integrating
against $\mu\otimes\mu$ gives $|I(\mu_\eta)-I(\mu)|\le2\eta$. Apply this to
the maximizer of (F3) and let $\eta\to0$.
\end{proof}

\begin{lemma}[$\Mp$ is $2$-Lipschitz]\label{lem:lip}
For nonempty compact $A,B\subset\R^2$,
$|\Mp(A)-\Mp(B)|\le2\,d_H(A,B)$.
\end{lemma}
\begin{proof}
Let $\eta=d_H(A,B)$ and let $\mu=\sum_ip_i\delta_{x_i}$ be a finitely
supported probability measure on $A$. For each $i$ choose $y_i\in B$ with
$|x_i-y_i|\le\eta$; this is possible since $B$ is compact and
$\dist(x_i,B)\le\eta$. Then $\nu=\sum_ip_i\delta_{y_i}\in\Prob(B)$, and
\[
I(\nu)=\sum_{i,j}p_ip_j|y_i-y_j|\ \ge\ \sum_{i,j}p_ip_j\big(|x_i-x_j|-2\eta\big)
=I(\mu)-2\eta .
\]
So $\Mp(B)\ge I(\mu)-2\eta$. Taking the supremum over $\mu$ and using
Lemma~\ref{lem:finite} gives $\Mp(B)\ge\Mp(A)-2\eta$. Exchange $A$ and $B$.
\end{proof}

\begin{lemma}[Mass moves to the boundary]\label{lem:bjorck}
For every compact convex $K\subset\R^2$, $\Mp(K)=\Mp(\partial K)$.
\end{lemma}
\begin{proof}
Since $\partial K\subset K$ (as $K$ is closed), (F1) gives
$\Mp(\partial K)\le\Mp(K)$. If $K$ has empty interior then $\partial K=K$
and there is nothing more to prove. For the reverse inequality, we split
each point of $K$ between the two ends of its horizontal chord. Fix $x\in K$.
The horizontal line through $x$ meets $K$ in a segment $[a,b]$, with $a$ the
leftmost and $b$ the rightmost point. Points just to the left of $a$ on that
line are not in $K$, so $a\in\partial K$, and likewise $b\in\partial K$.
Write $x=(1-t)a+tb$ with $t\in[0,1]$, and let
$\kappa_x=(1-t)\delta_a+t\delta_b$ (if $a=b$, then $x=a\in\partial K$ and
$\kappa_x=\delta_x$). Then $\kappa_x$ is a probability measure on $\partial K$
whose \emph{barycenter} $\int z\dd\kappa_x(z)$ is $x$.

Let $\mu=\sum_ip_i\delta_{x_i}$ be a finitely supported probability measure
on $K$, write $\kappa_i=\kappa_{x_i}$, and put
$\mu'=\sum_ip_i\kappa_i\in\Prob(\partial K)$. Then
\[
I(\mu')=\sum_{i,j}p_ip_j\sum_{a,b}\kappa_i(a)\kappa_j(b)\,|a-b|
\ \ge\ \sum_{i,j}p_ip_j\,\Big|\sum_{a,b}\kappa_i(a)\kappa_j(b)\,(a-b)\Big|
=\sum_{i,j}p_ip_j|x_i-x_j|=I(\mu).
\]
The inequality is the triangle inequality for a finite weighted sum of
vectors. The middle equality holds because
$\sum_{a,b}\kappa_i(a)\kappa_j(b)(a-b)=\sum_a\kappa_i(a)a-\sum_b\kappa_j(b)b
=x_i-x_j$. (Probabilistically: if $X'$ and $Y'$ are independent random
splits of $x_i$ and $x_j$, then $\mathbb E|X'-Y'|\ge|\mathbb E(X'-Y')|$.)
Hence $\Mp(\partial K)\ge I(\mu)$. By Lemma~\ref{lem:finite},
$\Mp(\partial K)\ge\Mp(K)$.
\end{proof}

\noindent Lemma~\ref{lem:bjorck} is a special case of the results of
Björck~\cite{Bjo56} quoted in Part~I. We include the short proof because it
shows so clearly why spreading mass outward never hurts.

\begin{lemma}[Widths]\label{lem:width}
Let $K,L\subset\R^2$ be nonempty and compact.
\begin{itemize}
\item[(a)] $D(K)=\max_uw_K(u)$. In particular, a body of constant width $1$
  has diameter $1$.
\item[(b)] $|h_K(u)-h_L(u)|\le d_H(K,L)$, and hence
  $|w_K(u)-w_L(u)|\le2\,d_H(K,L)$, for every unit vector $u$.
\end{itemize}
\end{lemma}
\begin{proof}
(a) If $x,y\in K$ with $x\ne y$, put $u=(x-y)/|x-y|$. Then
$|x-y|=\langle x,u\rangle+\langle y,-u\rangle\le h_K(u)+h_K(-u)=w_K(u)$.
Conversely, choose $x,y\in K$ with $\langle x,u\rangle=h_K(u)$ and
$\langle y,-u\rangle=h_K(-u)$. Then $w_K(u)=\langle x-y,u\rangle\le|x-y|\le
D(K)$.

(b) Let $\eta=d_H(K,L)$, and choose $x\in K$ with $\langle x,u\rangle=h_K(u)$
and $y\in L$ with $|x-y|\le\eta$. Then
$h_L(u)\ge\langle y,u\rangle\ge\langle x,u\rangle-|x-y|\ge h_K(u)-\eta$.
Exchange $K$ and $L$.
\end{proof}

\begin{proof}[Proof of Proposition~\ref{prop:cw}]
Let $\Kc$ be the set of planar convex bodies of constant width $1$.

\emph{Step 1: normalize the diameter.} By Theorem~\ref{thm:diam},
$\Gamma^+\le\pi/4<\infty$. By (F2), $\Mp(X)/D(X)=\Mp(X/D(X))$ and
$D(X/D(X))=1$. So $\Gamma^+=\sup\{\Mp(X):D(X)=1\}$.

\emph{Step 2: reduce to constant width.} Let $D(X)=1$. By the completion
theorem of Pál~\cite{Pal20} (see also~\cite{Leb21}, \cite[\S64]{BF34},
\cite{Egg58}), $X$ is contained in some $K\in\Kc$. By (F1) and
Lemma~\ref{lem:bjorck}, $\Mp(X)\le\Mp(K)=\Mp(\partial K)$. Conversely, each
$K\in\Kc$ is compact with $D(K)=1$ by Lemma~\ref{lem:width}(a), so
$\Mp(\partial K)=\Mp(K)\le\Gamma^+$. Therefore
\[
\Gamma^+=\sup_{K\in\Kc}\Mp(\partial K)=\sup_{K\in\Kc}\Mp(K).
\]

\emph{Step 3: compactness.} Let $\Kc_0=\{K\in\Kc:0\in K\}$. Every $K\in\Kc$
has a translate in $\Kc_0$, and $\Mp$ is translation invariant by (F2), so
the suprema over $\Kc$ and $\Kc_0$ agree. Each $K\in\Kc_0$ has diameter $1$
and contains $0$, so it lies in the closed unit disk $\bar B$. Let
$(K_n)$ be a sequence in $\Kc_0$. By the Blaschke selection
theorem~\cite{Bla16} (see also~\cite{Egg58}), some subsequence converges in
the Hausdorff distance to a nonempty compact convex set $L\subset\bar B$.
We check that $L\in\Kc_0$:
\begin{itemize}
\item $0\in L$, since $\dist(0,L)\le d_H(K_{n_j},L)\to0$ and $L$ is closed;
\item $w_L(u)=\lim_jw_{K_{n_j}}(u)=1$ for every $u$, by
  Lemma~\ref{lem:width}(b);
\item $L$ has nonempty interior. Otherwise $L$ contains no three
  non-collinear points, since it would then contain the triangle they span.
  So $L$ would lie in a line, and its width perpendicular to that line would
  be $0$.
\end{itemize}
So $\Kc_0$, with the Hausdorff metric, is sequentially compact, and hence
compact.

\emph{Step 4: continuity.} By Lemma~\ref{lem:lip}, $K\mapsto\Mp(K)$ is
$2$-Lipschitz on $\Kc_0$, hence continuous. A continuous function on a
compact metric space attains its maximum, at some $K^*\in\Kc_0$. By Steps 2
and 3 and Lemma~\ref{lem:bjorck},
$\Gamma^+=\Mp(K^*)=\Mp(\partial K^*)=\max_{K\in\Kc}\Mp(\partial K)$.
\end{proof}

\subsection{The local equation}
On arc~$1$ (radius $1$), let $\varphi\in[-\pi/6,\pi/6]$ be arc length
measured from the arc midpoint. Two points of the arc at parameters
$\varphi$ and $\psi$ are at distance
$|x(\varphi)-x(\psi)|=2|\sin\frac{\varphi-\psi}2|=f(\varphi-\psi)$, the
chord length, and $|\varphi-\psi|\le\pi/3$. For $0<|x|<2\pi$ one has
$f''=-f/4$, and $f'$ jumps from $-1$ to $+1$ at $0$. Hence, as
distributions on $(-2\pi,2\pi)$,
\[
\Big(\partial^2+\tfrac14\Big)f=2\delta_0 .
\]
(On all of $\R$, $f$ is $2\pi$-periodic with a cusp at every $2\pi k$, and
$(\partial^2+\frac14)f=2\sum_{k\in\mathbb Z}\delta_{2\pi k}$; only the term
$k=0$ matters here, since $|\varphi-\psi|\le\pi/3<2\pi$.) Hence, as
distributions on the open arc $-\pi/6<\varphi<\pi/6$,
$(\partial^2+\frac14)U_{\mu_0}=2\rho+G$ with
$G=(\partial^2+\frac14)V_{\rm other}$. Atoms at the endpoints of arc~$1$ lie
on its circle and contribute only at the endpoints. On the interior of the
support $U_{\mu_0}=\Mp$, so $(\partial^2+\frac14)U_{\mu_0}=\Mp/4$, and
$2\rho=\Mp/4-G$.

\subsection{Proof of Lemma~\ref{lem:jump}}
Put $F=\Mp/4-G$. It is analytic near $e$, since the nearest mass off arc~$1$
is at distance of order $\ell$. Orient so that the support is $\varphi<e$
and the gap is $\varphi>e$, and let $s=\varphi-e$. On the support
$\rho=F/2\ge0$. In the gap $\rho=0$, so
$(U-\Mp)''+\frac14(U-\Mp)=-F$. With no atom at $e$, $U$ is $C^1$, and
$U-\Mp=(U-\Mp)'=0$ at $e$. Solving the differential equation by Taylor
expansion gives $U-\Mp=-\frac12F(e)s^2-\frac16F'(e)s^3+O(s^4)$. The
condition $U\le\Mp$ in the gap needs $F(e)\ge0$, and needs $F'(e)\ge0$ if
$F(e)=0$. Positivity on the support needs $F'(e)\le0$ if $F(e)=0$. So either
$F(e)>0$, a jump of size $F(e)/2$, or $F(e)=F'(e)=0$, and then $\rho$
vanishes at least quadratically.

%======================================================================
\section{The rendezvous value}\label{app:rv}
%======================================================================
Gross~\cite{Gross64} discovered an intriguing fact. If $X$ is a compact,
connected metric space, there is a unique number $r(X)$, the
\emph{rendezvous value}, with the following property: for any finitely many
points $x_1,\dots,x_n\in X$ there is a point $y\in X$ whose average distance
to them is exactly $r(X)$. Cleary, Morris and Yost~\cite{CMY86} call it the
``magic number'' of $X$.

By Wolf's theorem (Part~I, Appendix~B), $r(\Rc)<\Mp(\Rc)$ whenever
$U_{\mu_0}$ is not constant, which, numerically, is the case
(Section~\ref{sec:gaps}). Since $r\ge\min_\Rc U_\nu$ for every probability
measure $\nu$, the discrete optimum at $m=32000$ gives
\[
0.6675277364199\ \le\ r(\Rc)\ <\ \Mp(\Rc)\approx0.6675277364324
\]
numerically. The lower end is the minimum of $U_{\mu_w}$ over the fine grid
at $m=32000$ (the true minimum differs from it by $O(h_g^2)$), and the strict
upper inequality is Wolf's theorem. Hence
$0<\Mp(\Rc)-r(\Rc)\lesssim1.25\times10^{-11}$, essentially the depth of the
dip. This is consistent with Nickolas--Yost's
$[0.6675276,\,0.6675284]$~\cite{NY88, Pil01}. It refutes Wolf's
conjecture~\cite{Wolf97} that $r(\Rc)=\Mp(\Rc)$, though only in the eleventh
digit. Gross~\cite{Gross64} asked for $\sup r/D$ over plane sets, and the
Reuleaux triangle is the conjectured maximizer~\cite{CMY86,NY88}. Since
$r\le\Mp$, Conjecture~\ref{conj:reuleaux} would give an upper bound.

%======================================================================
\section{Numerical method}\label{app:num}
%======================================================================
\begin{itemize}
\item \textbf{Symmetry reduction.} The nodes are $\varphi_i=ih$,
  $i=0,\dots,m$, $h=\pi/(6m)$, on arc~$1$. The orbit sizes are
  $3,6,\dots,6,3$ (the midpoint and the corner have stabilizers of order
  $2$). The reduced matrix
  $D^{\rm red}_{ij}=\frac1{{\rm stab}_j}\sum_{g}|x_i-gx_j|$ acts on per-point
  weights; the total mass is $\sum_i{\rm mult}_iw_i$. The cost is that of an
  $(m+1)$-square dense solve, instead of a $6m$-square one.
\item \textbf{Signed problem.} One solve of $D^{\rm red}s=\mathbf1$, rescaled
  to mass one, gives the signed discrete constant
  $M_n=1/\sum{\rm mult}_is_i$, a lower bound for $M(\Rc)$. For nested node
  sets it is nondecreasing, and it converges to $M(\Rc)$
  (Lemma~\ref{lem:discrete}).
\item \textbf{Positive problem.} We use an active set, warm-started from the
  negative signed weights. Nodes with negative weight are dropped. Dropped
  nodes whose potential exceeds the current value by more than a relative
  tolerance $10^{-12}$ are restored (KKT). Dropped rows are overwritten in
  place by unit rows, so no submatrices are copied. A repeated active set
  stops the iteration. Convergence took $1,1,1,2,5,9,17$ iterations for
  $m=1000,\dots,64000$, and the dropped nodes were always contiguous and
  adjacent to the corner.
\item \textbf{Upper bound.} The potential $U_{\mu_w}$ is evaluated directly
  on a grid $16\times$ finer than the nodes. Proposition~\ref{prop:cert}
  then gives a bracket that does not depend on the accuracy of the linear
  solves. Symmetric weights make the half-arc search exact.
\item \textbf{Cost.} The reduced matrix needs $8(m+1)^2$ bytes ($8.2$\,GB at
  $m=32000$). At $m=64000$ ($384000$ points) the run took $10.5$ hours on $2$
  cores with a peak of $153$ GB (about $4.7$ copies of the matrix; $6.5$ at
  $m=32000$, where \texttt{LinearSolve::luc} was raised). Time scales roughly
  as $m^2$ (assembly) plus $m^3$ per iteration (factorization).
\item \textbf{High-precision check.} For $m\le32000$ the discrete problems
  were re-solved on the saved active sets in high precision. For $m\le4000$
  this was done by direct $50$-digit solves (\texttt{reuleauxGapHP}). For
  $m=4000,\dots,32000$ it was done by mixed-precision iterative
  refinement~\cite{Hig02} (\texttt{reuleauxGapRefine}): one 
  machine-precision LU, with residuals computed in high-precision
  arithmetic ($30$--$40$ significant digits; \texttt{Precision[Dhp]} is
  $29.76$ at $m=32000$). Each step
  gains $7$--$9$ digits (condition number $10^7$--$10^{8.5}$), and three
  steps suffice. The high-precision matrix takes about $110$ bytes per entry:
  $30$\,GB at $m=16000$ and $113$\,GB at $m=32000$.
\end{itemize}

%======================================================================
\section{Mathematica code}\label{app:code}
%======================================================================
\begin{lstlisting}
(* reuleaux.wl -- maximal energies M+ and (signed, discrete) M of the boundary
   of the Reuleaux triangle of width 1. Symmetry-reduced dense method.

   The positive problem is solved by an active-set iteration on the 1/6-arc
   node set; certified bounds (valid regardless of the conditioning of the
   linear solves, up to floating-point rounding) are
       lower - nodeCheck  <=  M+  <=  2 (max U + hg^2/8) - lower + nodeCheck.
   Cost at m = 32000 (192000 points): about 55 min on 2 cores, 54 GB peak;
   LinearSolve::luc warnings occur there and are recorded under "messages".

   High-precision check of the discrete gap M_n - M+_n (it is ~6e-18, far
   below machine epsilon): reuleauxGapHP (direct high-precision solves) and
   reuleauxGapRefine (mixed-precision iterative refinement). Both re-solve
   the two discrete problems on the active set saved by reuleauxRun.      *)

$HistoryLength = 0;
ClearAll[reuleauxGeometry, reuleauxPoint, reuleauxMplus, reuleauxFullCheck,
  reuleauxLSWGrid, reuleauxRun, reuleauxSummary, richardson,
  reuleauxGapHP, reuleauxGapRefine];

(* vertices on the circle of radius 1/Sqrt[3]; arc k is centred at V[[k]] *)
reuleauxGeometry[] := Module[{th = N[Pi/2 + 2 Pi Range[0, 2]/3]},
  {th, (1/Sqrt[3.]) Transpose[{Cos[th], Sin[th]}]}];

(* points of arc k at parameters s*ph: ph = 0 arc midpoint, |ph| = Pi/6 corner;
   arc length = ph (radius 1) *)
reuleauxPoint[k_, s_, ph_List, {th_, V_}] :=
  Transpose[{V[[k, 1]] + Cos[th[[k]] + Pi + s ph],
             V[[k, 2]] + Sin[th[[k]] + Pi + s ph]}];

Options[reuleauxMplus] = {"Refine" -> 16, "BlockSize" -> 2000, "MaxIter" -> 60,
   "KKTTol" -> 10^-12, "ProgressFile" -> None};

reuleauxMplus[m_Integer /; m >= 2, OptionsPattern[]] := Catch@
 Module[{refine = OptionValue["Refine"], bs = OptionValue["BlockSize"],
   maxit = OptionValue["MaxIter"], tol = N@OptionValue["KKTTol"],
   pf = OptionValue["ProgressFile"], plog,
   geo, h, phis, X, stab, mult, Imgs, Dred, one, s0, lamS, wS, drop = {}, saved,
   rhs, sol, lower, w, U, it = 0, conv = False, cycled = False, seen = {}, wDrop,
   neg, viol, active, wv, ImgsA, tg, ug, nodeIdx, hg, umax, i0, ident, nc},
  plog[stage_] := If[pf =!= None, PutAppend[{DateString[], m, stage, it,
      Length[drop], "GB", MemoryInUse[]/2.^30, MaxMemoryUsed[]/2.^30}, pf]];
  geo = reuleauxGeometry[];
  h = N[Pi/6]/m; phis = h Range[0, m];
  X = reuleauxPoint[1, 1, phis, geo];
  stab = ConstantArray[1., m + 1]; stab[[{1, m + 1}]] = 2.;
  mult = 6/stab;                                   (* orbit sizes 3, 6, ..., 6, 3 *)
  Imgs = Flatten[Table[reuleauxPoint[k, s, phis, geo], {k, 3}, {s, {1, -1}}], 1];

  (* symmetry-reduced distance matrix, filled in place, row block by row block *)
  Dred = ConstantArray[0., {m + 1, m + 1}];
  Do[Dred[[blk]] = (#/stab) & /@ Fold[#1 + DistanceMatrix[X[[blk]], #2] &, 0., Imgs],
   {blk, Partition[Range[m + 1], UpTo[bs]]}];
  If[! MatrixQ[Dred, NumberQ], Throw[$Failed]];
  one = ConstantArray[1., m + 1];
  plog["Dred built"];

  (* SIGNED problem on the node set: one unconstrained solve *)
  s0 = LinearSolve[Dred, one];
  If[! VectorQ[s0, NumberQ], Throw[$Failed]];
  lamS = 1/(mult . s0); wS = lamS s0;              (* mult . wS = 1, potential = lamS *)
  plog["signed solved"];

  (* POSITIVE problem: active set, warm start = negative signed weights.
     Dropped rows are overwritten in place by unit rows (no submatrix copies);
     wDrop is the active set that the current w actually solves. *)
  drop = Flatten@Position[wS, _?Negative];
  While[it < maxit,
   it++; plog["iteration"];
   If[MemberQ[seen, drop], cycled = True; Break[]];   (* active set revisited *)
   AppendTo[seen, drop];
   rhs = one;
   If[drop =!= {},
    saved = Dred[[drop]];
    Dred[[drop]] = ConstantArray[0., {Length[drop], m + 1}];   (* zero ROWS *)
    Do[Dred[[i, i]] = 1., {i, drop}]; rhs[[drop]] = 0.];
   sol = LinearSolve[Dred, rhs];
   If[drop =!= {}, Dred[[drop]] = saved; saved = Null];        (* restore first *)
   If[! VectorQ[sol, NumberQ], Throw[$Failed]];
   If[drop =!= {}, sol[[drop]] = 0.];
   lower = 1/(mult . sol); w = lower sol; wDrop = drop;
   neg = Flatten@Position[w, _?Negative];
   If[neg =!= {}, drop = Union[drop, neg]; Continue[]];
   U = Dred . w;                                    (* potential at all nodes *)
   viol = Select[drop, U[[#]] - lower > tol Abs[lower] &];   (* KKT violators *)
   If[viol === {}, conv = True; Break[]];
   drop = Complement[drop, viol]];
  drop = wDrop;                                     (* keep w, drop, U consistent *)
  U = Dred . w;
  active = Complement[Range[m + 1], drop];
  plog["grid potential"];

  (* potential on a grid 'refine' times finer than the nodes (half-arc suffices);
     computed directly, independent of the accuracy of LinearSolve *)
  wv = w[[active]]/stab[[active]];
  ImgsA = #[[active]] & /@ Imgs;
  tg = (h/refine) Range[0, refine m];
  ug = Join @@ Table[Fold[#1 + DistanceMatrix[blk, #2] . wv &, 0., ImgsA],
     {blk, Partition[reuleauxPoint[1, 1, tg, geo], UpTo[bs]]}];
  nodeIdx = refine Range[0, m] + 1;
  hg = h/refine; umax = Max[ug];
  nc = Max[Abs[ug[[nodeIdx[[active]]]] - lower]];  (* |I(mu_w) - lower| <= nc *)
  i0 = If[drop === {}, None, Min[drop] - 1];        (* last active node before gap *)
  (* M - M+ for the discrete problems (direct difference is at rounding level) *)
  ident = If[drop === {}, 0.,
    Total[mult[[drop]] wS[[drop]] (U[[drop]] - lower)]];

  <|"m" -> m, "n" -> 6 m, "iterations" -> it, "converged" -> conv,
   "cycled" -> cycled, "kktTol" -> tol,
   "M+ lower" -> lower,
   "M+ upper" -> 2 umax - lower,
   "M+ upper rigorous" -> 2 (umax + hg^2/8) - lower,   (* curvature lemma, kappa = 1 *)
   "M+ lower certified" -> lower - nc,
   "M+ upper certified" -> 2 (umax + hg^2/8) - lower + nc,
   "M signed discrete" -> lamS,
   "M - M+ (direct)" -> lamS - lower,
   "M - M+ (identity)" -> ident,
   "cornerMass" -> 3 w[[m + 1]], "signedCornerMass" -> 3 wS[[m + 1]],
   "support" -> Round[Total[mult[[active]]]], "dropped" -> drop,
   "contiguous" -> (drop === {} || drop === Range[Min[drop], m]),
   "negativeSigned" -> Flatten@Position[wS, _?Negative],
   "nodeCheck" -> nc,
   "kktDropped" -> If[drop === {}, Missing["none"], Max[U[[drop]] - lower]],
   "gapBracket" -> If[i0 === None, {0., 0.}, N[Pi/6] - phis[[{Min[drop], i0}]]],
   "minDip" -> If[i0 === None, Missing["none"], Min[ug[[nodeIdx[[i0]] ;;]] - lower]],
   "edgeDensity" -> If[i0 === None, Missing["none"], w[[i0]]/h],
   "density" -> Transpose[{phis[[;; m]], w[[;; m]]/h}],
   "signedDensity" -> Transpose[{phis[[;; m]], wS[[;; m]]/h}],
   "phis" -> phis, "w" -> w, "wS" -> wS|>]

(* check: reduced signed constant vs. unreduced solve on 6m points (~1e-16) *)
reuleauxFullCheck[m_Integer : 40] := Module[{geo = reuleauxGeometry[], ph, pts, s, r},
  ph = N[(Pi/6) Range[-m, m - 1]/m];               (* each corner once *)
  pts = Flatten[Table[reuleauxPoint[k, 1, ph, geo], {k, 3}], 1];
  s = LinearSolve[DistanceMatrix[pts], ConstantArray[1., Length[pts]]];
  r = reuleauxMplus[m];
  <|"signed: reduced - full" -> r["M signed discrete"] - 1/Total[s],
    "all weights positive" -> Min[s] > 0, "nodeCheck" -> r["nodeCheck"]|>]

(* LSW's grid: 1365 equal steps per arc, N = 4095 *)
reuleauxLSWGrid[perArc_Integer : 1365] := Module[{geo = reuleauxGeometry[], ph, pts, s, lam},
  ph = N[-Pi/6 + (Pi/3) Range[0, perArc - 1]/perArc];
  pts = Flatten[Table[reuleauxPoint[k, 1, ph, geo], {k, 3}], 1];
  s = LinearSolve[DistanceMatrix[pts], ConstantArray[1., Length[pts]]];
  lam = 1/Total[s];
  <|"N" -> Length[pts], "lambda" -> lam, "minW" -> Min[lam s],
    "cornerAtoms" -> (lam s)[[{1, perArc + 1, 2 perArc + 1}]]|>]

(* cluster driver: saves each result (with any messages it produced) and a running
   summary; a kill-safe progress log is appended to base_progress.m *)
reuleauxRun[ms_List, base_String, opts : OptionsPattern[]] :=
 Module[{summary = <||>, t, r, n0, msgs, logf = base <> "_progress.m", log},
  log[x__] := PutAppend[{DateString[], x}, logf];
  Do[
   log[m, "start", "GB in use", MemoryInUse[]/2.^30];
   n0 = Length[$MessageList];
   {t, r} = AbsoluteTiming[reuleauxMplus[m, opts]];
   msgs = Union[ToString /@ Drop[$MessageList, n0]];      (* e.g. "LinearSolve::luc" *)
   If[! AssociationQ[r],                                   (* genuine failure only *)
    log[m, "FAILED", t, Head[r], msgs];
    Print[m, ": FAILED (", Head[r], "); messages ", msgs]; Break[]];
   r = Append[r, "messages" -> msgs];
   Put[r, base <> "_m" <> ToString[m] <> ".m"];
   summary[m] = Append[KeyTake[r, {"n", "iterations", "converged", "cycled",
       "M+ lower", "M+ upper", "M+ upper rigorous", "M+ lower certified",
       "M+ upper certified", "nodeCheck", "M signed discrete",
       "M - M+ (direct)", "M - M+ (identity)", "cornerMass", "signedCornerMass",
       "support", "contiguous", "gapBracket", "minDip", "edgeDensity",
       "kktDropped", "messages"}], "seconds" -> t];
   Put[summary, base <> "_summary.m"];
   log[m, "saved", t, r["converged"], r["iterations"], msgs,
    "peak GB", MaxMemoryUsed[]/2.^30];
   Print[m, ": ", Round[t, 0.1], " s; converged ", r["converged"],
    If[r["cycled"], " (CYCLED)", ""], "; iterations ", r["iterations"],
    "; support ", r["support"], "; nodeCheck ", ScientificForm[r["nodeCheck"], 2],
    If[msgs =!= {}, "; MESSAGES " <> ToString[msgs], ""],
    "; peak memory ", NumberForm[MaxMemoryUsed[]/2.^30, 3], " GB"];
   r = Null; ClearSystemCache[], {m, ms}];
  summary]

(* one Richardson step for errors O(h^2), assuming successive m double *)
richardson[x_List] := Table[(4 x[[i + 1]] - x[[i]])/3, {i, Length[x] - 1}];

reuleauxSummary[summary_Association] := Module[{ms = Sort[Keys[summary]], f, g},
  f[key_] := summary[#][key] & /@ ms;
  g[key_] := Lookup[summary[#], key, Missing["n/a"]] & /@ ms;
  If[Length[ms] > 1 && Union[Ratios[ms]] =!= {2},
   Print["reuleauxSummary: successive m do not double; Richardson rows invalid"]];
  Column[{
    TableForm[Transpose[{ms,
        NumberForm[#, 15] & /@ f["M+ lower"],
        NumberForm[#, 15] & /@ f["M+ upper rigorous"],
        ScientificForm[#, 2] & /@ g["nodeCheck"],
        NumberForm[#, 15] & /@ f["M signed discrete"],
        ScientificForm[#, 3] & /@ f["M - M+ (identity)"],
        f["support"], g["iterations"], Round /@ f["seconds"]}],
     TableHeadings -> {None, {"m", "M+ lower", "M+ upper (rig.)", "nodeCheck",
        "M (signed, disc.)", "M-M+ (identity)", "support", "iter", "sec"}}],
    Row[{"Richardson M+ from lower: ", NumberForm[#, 15] & /@ richardson[f["M+ lower"]]}],
    Row[{"Richardson M+ from upper: ", NumberForm[#, 15] & /@ richardson[f["M+ upper rigorous"]]}],
    Row[{"Richardson M from signed: ", NumberForm[#, 15] & /@ richardson[f["M signed discrete"]]}],
    Row[{"Richardson M-M+ (identity): ", ScientificForm[#, 4] & /@ richardson[f["M - M+ (identity)"]]}]}]]

(* ======================================================================
   HIGH-PRECISION CHECK OF THE DISCRETE GAP  M_n - M+_n
   ----------------------------------------------------------------------
   Both functions read base_m<m>.m written by reuleauxRun, take its active
   set ("dropped"), and re-solve the signed and the positive discrete
   problems in high precision on the same node set.

   Optimality.  I is strictly concave on mass-one measures (the distance
   kernel is strictly conditionally negative definite), so for the positive
   problem the KKT conditions are sufficient as well as necessary:
       "minActiveWeight" > 0   and   "kktDropped" < 0
   prove that the saved active set is the exact discrete optimum.

   The gap is computed three ways, which must agree:
       "gap direct"   = M_n - M+_n             (meaningful only in high precision)
       "gap identity" = sum over dropped i of mult_i wS_i (U_i - M+_n)
       "gap energy"   = -(wS - w)^T diag(mult) D (wS - w) = -I(nu_n - mu_n) > 0
   "gap machine (identity)" is the double-precision value from reuleauxRun.
   Mathematica's precision tracking is a first-order error estimate, not
   interval arithmetic.

   Observed: m = 2000, 4000 (direct, prec 50) and m = 4000, 8000 (refined,
   prec 40) agree to 22 digits among the three forms and between the two
   methods; the double-precision gaps are high by 4e-23, 3e-22, 9e-23.
   ====================================================================== *)

(* Direct solves in arbitrary precision.  Cost ~ m^3 in software
   arithmetic: practical for m <= 4000.  If Precision[Dhp] prints as
   MachinePrecision, DistanceMatrix has fallen back to machine numbers;
   then use Outer[Norm[#1 - #2] &, X, #2, 1] instead. *)
reuleauxGapHP[m_Integer, prec_Integer : 50, base_String : "reuleaux"] :=
 Module[{r, drop, act, th, V, geo, h, phis, X, stab, mult, Imgs, Dhp, one,
   s, lamS, wS, sol, lam, w, U, d},
  r = Get[base <> "_m" <> ToString[m] <> ".m"];
  drop = r["dropped"]; act = Complement[Range[m + 1], drop];
  (* geometry and nodes in precision prec; stab and mult exact *)
  th = N[Pi/2 + 2 Pi Range[0, 2]/3, prec];
  V = (1/Sqrt[N[3, prec]]) Transpose[{Cos[th], Sin[th]}]; geo = {th, V};
  h = N[Pi/6, prec]/m; phis = h Range[0, m];
  X = reuleauxPoint[1, 1, phis, geo];
  stab = ConstantArray[1, m + 1]; stab[[{1, m + 1}]] = 2; mult = 6/stab;
  Imgs = Flatten[Table[reuleauxPoint[k, sg, phis, geo], {k, 3}, {sg, {1, -1}}], 1];
  Dhp = (#/stab) & /@ Fold[#1 + DistanceMatrix[X, #2] &, 0, Imgs];
  Print["Precision[Dhp] = ", Precision[Dhp]];        (* should be close to prec *)
  one = ConstantArray[1, m + 1];
  (* signed problem on all nodes *)
  s = LinearSolve[Dhp, one]; lamS = 1/(mult . s); wS = lamS s;
  (* positive problem: equilibrium on the active nodes only *)
  sol = LinearSolve[Dhp[[act, act]], one[[act]]];
  lam = 1/(mult[[act]] . sol);
  w = ConstantArray[0, m + 1]; w[[act]] = lam sol;
  U = Dhp . w; d = wS - w;
  <|"m" -> m, "precision" -> Precision[lamS - lam],
   "minActiveWeight" -> Min[w[[act]]],               (* must be > 0 *)
   "kktDropped" -> Max[U[[drop]] - lam],             (* must be < 0 *)
   "gap direct" -> lamS - lam,
   "gap identity" -> Total[mult[[drop]] wS[[drop]] (U[[drop]] - lam)],
   "gap energy" -> -(mult d) . (Dhp . d),
   "gap machine (identity)" -> r["M - M+ (identity)"]|>]

(* Mixed-precision iterative refinement.  The matrix is built in precision
   prec, factored ONCE in machine precision (full and active systems), and
   each step computes the residual in high precision and corrects with the
   machine LU.  A step gains about 16 - log10(cond) digits (about 9 here,
   cond ~ 1e7), at O(m^2) cost.  Check the printed residual history: it must
   fall to about 10^-prec; if it stalls (possible at m = 32000, where the
   machine LU raised LinearSolve::luc), the result is not valid.
   Validate first at m = 4000 against reuleauxGapHP[4000].
   Memory (MaxMemoryUsed after assembly): 2.6 GB at m = 4000, 8.4 GB at
   m = 8000; expect about 4x per doubling of m.  bs = rows per block. *)
reuleauxGapRefine[m_Integer, prec_Integer : 40, nref_Integer : 4,
  bs_Integer : 1000, base_String : "reuleaux"] :=
 Module[{r, drop, act, th, V, geo, h, phis, X, stab, mult, Imgs, Dhp, Dm, ls, lsA,
   one, pad, s, sA, res, resA, lamS, lam, wS, w, U, d, hist = {}},
  r = Get[base <> "_m" <> ToString[m] <> ".m"];
  drop = r["dropped"]; act = Complement[Range[m + 1], drop];
  th = N[Pi/2 + 2 Pi Range[0, 2]/3, prec];
  V = (1/Sqrt[N[3, prec]]) Transpose[{Cos[th], Sin[th]}]; geo = {th, V};
  h = N[Pi/6, prec]/m; phis = h Range[0, m];
  X = reuleauxPoint[1, 1, phis, geo];
  stab = ConstantArray[1, m + 1]; stab[[{1, m + 1}]] = 2; mult = 6/stab;
  Imgs = Flatten[Table[reuleauxPoint[k, sg, phis, geo], {k, 3}, {sg, {1, -1}}], 1];
  (* high-precision reduced matrix, built in row blocks to limit temporaries *)
  Dhp = Join @@ Table[(#/stab) & /@ Fold[#1 + DistanceMatrix[X[[blk]], #2] &, 0, Imgs],
     {blk, Partition[Range[m + 1], UpTo[bs]]}];
  Print["Precision[Dhp] = ", Precision[Dhp], "; GB ", MaxMemoryUsed[]/2.^30];
  (* machine-precision factorizations, reused for every refinement step *)
  Dm = N[Dhp]; ls = LinearSolve[Dm]; lsA = LinearSolve[Dm[[act, act]]]; Dm = Null;
  one = ConstantArray[1, m + 1];
  pad[v_] := ReplacePart[ConstantArray[0, m + 1], Thread[act -> v]];  (* active -> all *)
  (* initial machine solutions, promoted to precision prec *)
  s  = SetPrecision[ls[N[one]], prec];
  sA = SetPrecision[lsA[N[one[[act]]]], prec];
  Do[
   res  = one - Dhp . s;                             (* residuals in high precision *)
   resA = one[[act]] - (Dhp . pad[sA])[[act]];
   AppendTo[hist, {k, Max[Abs[res]], Max[Abs[resA]]}];
   Print["step ", k, ": residuals ", N[Max[Abs[res]]], ", ", N[Max[Abs[resA]]]];
   s  += SetPrecision[ls[N[res]], prec];             (* machine-LU corrections *)
   sA += SetPrecision[lsA[N[resA]], prec], {k, nref}];
  lamS = 1/(mult . s); wS = lamS s;
  lam = 1/(mult[[act]] . sA); w = pad[lam sA];
  U = Dhp . w; d = wS - w;
  <|"m" -> m, "residuals" -> hist,
   "minActiveWeight" -> Min[w[[act]]],               (* must be > 0 *)
   "kktDropped" -> Max[U[[drop]] - lam],             (* must be < 0 *)
   "gap direct" -> lamS - lam,
   "gap identity" -> Total[mult[[drop]] wS[[drop]] (U[[drop]] - lam)],
   "gap energy" -> -(mult d) . (Dhp . d),
   "gap machine (identity)" -> r["M - M+ (identity)"]|>]
\end{lstlisting}

\paragraph{How to run it.} With \texttt{wolframscript -file run\_reuleaux.wls}:
\begin{lstlisting}
If[$InputFileName =!= "", SetDirectory[DirectoryName[$InputFileName]]];
Get["reuleaux.wl"];
Print[reuleauxFullCheck[]];          (* difference ~1e-16 *)
Print[reuleauxLSWGrid[]];            (* check "minW" > 0 *)
(* writes reuleaux_m<m>.m, reuleaux_summary.m and reuleaux_progress.m;
   m = 32000 needs ~55 min (2 cores) and ~54 GB *)
summary = reuleauxRun[{1000, 2000, 4000, 8000, 16000, 32000}, "reuleaux"];
Print[reuleauxSummary[summary]];

(* high-precision check of M_n - M+_n; reads the saved reuleaux_m<m>.m *)
Print[reuleauxGapHP[2000]];          (* direct 50-digit solves *)
Print[reuleauxGapHP[4000]];
Print[reuleauxGapRefine[4000]];      (* validation: must match reuleauxGapHP[4000] *)
Print[reuleauxGapRefine[8000]];      (* ~8.4 GB *)
\end{lstlisting}

\subsection*{Acknowledgement}
Anthropic Claude Opus 5.5 played a crucial role in turning 
my conjectures into theorems: to say that the AI model merely ``assisted'' 
would be an understatement.  It performed an absolutely essential research 
role throughout every aspect of the paper.  No AI funding whatsoever for 
this study was received.


\begin{thebibliography}{99}
\bibitem{Bar1860} E.~Barbier, Note sur le probl\`eme de l'aiguille et le
jeu du joint couvert, \emph{J.\ Math.\ Pures Appl.}\ (2) 5 (1860) 273--286.
\bibitem{Bjo56} G.~Bj\"orck, Distributions of positive mass, which maximize
a certain generalized energy integral, \emph{Ark.\ Mat.}\ 3 (1956) 255--269.
\bibitem{Bla15} W.~Blaschke, Konvexe Bereiche gegebener konstanter Breite
und kleinsten Inhalts, \emph{Math.\ Ann.}\ 76 (1915) 504--513.
\bibitem{Bla16} W.~Blaschke, \emph{Kreis und Kugel}, Veit \& Comp., Leipzig, 1916.
\bibitem{BF34} T.~Bonnesen and W.~Fenchel, \emph{Theorie der konvexen
K\"orper}, Springer, Berlin, 1934; English transl.\ by L.~F.~Boron, 
C.~O.~Christenson and B.~Stafford~Smith, \emph{Theory of Convex Bodies}, 
BCS Associates, Moscow, Idaho, 1987.
\bibitem{CMY86} J.~Cleary, S.~A.~Morris and D.~Yost, Numerical
geometry -- numbers for shapes, \emph{Amer.\ Math.\ Monthly} 93 (1986)
260--275.
\bibitem{Egg52} H.~G.~Eggleston, A proof of Blaschke's theorem on the
Reuleaux triangle, \emph{Quart.\ J.\ Math.\ Oxford} (2) 3 (1952) 296--297.
\bibitem{Egg58} H.~G.~Eggleston, \emph{Convexity}, Cambridge Univ.\ Press, 1958.
\bibitem{FinchI} S.~Finch, When positivity matters: maximal distance
integrals on curves and surfaces, arXiv:2611.31045 (2026).
\bibitem{Gross64} O.~Gross, The rendezvous value of a metric space, \emph{Ann.\
of Math.\ Stud.} 2 (1964) 49--53.
\bibitem{Hig02} N.~J.~Higham, \emph{Accuracy and Stability of Numerical
Algorithms}, $2^{\text{nd}}$ ed., SIAM, Philadelphia, 2002.
\bibitem{HNW11} A.~Hinrichs, P.~Nickolas and R.~Wolf, A note on the metric
geometry of the unit ball, \emph{Math.\ Z.}\ 268 (2011) 887--896.
\bibitem{LSW00} G.~Larcher, W.~Ch.~Schmid and R.~Wolf, On the approximation
of certain mass distributions appearing in distance geometry, \emph{Acta
Math.\ Hungar.}\ 87 (2000) 295--316.
\bibitem{Leb21} H.~Lebesgue, Sur quelques questions de minimum, relatives
aux courbes orbiformes, et sur leurs rapports avec le calcul des
variations, \emph{J.\ Math.\ Pures Appl.}\ (8) 4 (1921) 67--96.
\bibitem{NY88} P.~Nickolas and D.~Yost, The average distance property for
subsets of Euclidean space, \emph{Arch.\ Math.}\ 50 (1988) 380--384.
\bibitem{Pal20} J.~P\'al, \"Uber ein elementares Variationsproblem,
\emph{Danske Vid.\ Selsk.\ Math.-Fys.\ Medd.}, v.~3 (1920) n.~2, 1--35 .
\bibitem{Pil01} F.~Pillichshammer, A note on the sum of distances under
a diameter constraint, \emph{Arch.\ Math.\ (Basel)}\ 77 (2001) 195--199.
\bibitem{Reu1876} F.~Reuleaux, \emph{Theoretische Kinematik}, Vieweg,
Braunschweig, 1875; English transl.\ by A.~B.~W.~Kennedy, \emph{The
Kinematics of Machinery}, Macmillan, London, 1876.
\bibitem{RG27} L.~F.~Richardson and J.~A.~Gaunt, The deferred approach to
the limit, \emph{Phil.\ Trans.\ Roy.\ Soc.\ London A} 226 (1927) 299--361.
\bibitem{Wolf97} R.~Wolf, On the average distance property and certain
energy integrals, \emph{Ark.\ Mat.}\ 35 (1997) 387--400.
\end{thebibliography}
\end{document}